\documentclass[reqno,a4paper]{amsart}
\usepackage[utf8]{inputenc}
\usepackage[T1]{fontenc}
\usepackage{amssymb,amsthm,amsmath}
\usepackage[english]{babel}
\usepackage{hyperref}

\theoremstyle{plain}
\newtheorem{theorem}[subsection]{Theorem}
\newtheorem{proposition}[subsection]{Proposition}
\newtheorem{corollary}[subsection]{Corollary}
\newtheorem{lemma}[subsection]{Lemma}

\newcommand{\defn}{\textbf}
\newcommand{\Z}{\ensuremath{\mathbb{Z}}}
\newcommand{\N}{\ensuremath{\mathbb{N}}}
\newcommand{\F}{\ensuremath{\mathbb{F}}}
\newcommand{\V}{\ensuremath{\mathcal{V}}}
\newcommand{\C}{\ensuremath{\mathcal{C}}}
\newcommand{\Gp}{\ensuremath{\mathsf{Gp}}}
\newcommand{\Pt}{\ensuremath{\mathsf{Pt}}}
\newcommand{\LACC}{\textup{(LACC)}}
\DeclareMathOperator{\Ker}{Ker}
\DeclareMathOperator{\Heis}{Heis}
\DeclareMathOperator{\Hom}{Hom}
\DeclareMathOperator{\supp}{supp}

\begin{document}

\title[Locally algebraically cartesian closed varieties of groups]{Locally algebraically cartesian closed \\ varieties of groups}
\author{Xabier García-Martínez}
\address[Xabier García-Martínez]{CITMAga \& Universidade de Santiago de Compostela, Departamento de
  Matemáticas, E--15782 Santiago de Compostela, Spain}
\email{xabier.garcia@usc.gal}
\thanks{Supported by grant PID2024-155502NB-I00 funded by MICIU/AEI/10.13039/501100011033 and by
ERDF/EU, and by Xunta de Galicia through the Competitive Reference Groups (GRC), ED431C 2023/31.}

\begin{abstract}
We prove that a variety of groups is locally algebraically cartesian closed if and only if it is
either abelian or the variety of all groups. This is further evidence that, in the semi-abelian
setting, non-abelian locally
algebraically cartesian closed categories are rare, and that the two main known examples, groups
and Lie algebras, play a very special role amongst them.
Our proof uses no identities at all: it relies only on group theory and on the
closure of varieties under subgroups, quotients and products.
\end{abstract}

\maketitle

\section{Introduction}\label{Section Introduction}

A category with finite limits is \emph{locally algebraically cartesian closed}, \LACC\ for short,
when every change-of-base functor between its categories of points has a right adjoint. This
condition was introduced by Gray in his PhD thesis~\cite{Gray-thesis}, see
also~\cite{BG,Gray}. It holds in every abelian category, where all change-of-base functors are
equivalences, in the category~$\Gp$ of all groups~\cite{Gray}, and in the category of Lie algebras
over any commutative ring~\cite{Gray-Lie}. It is natural to look for new examples amongst
semi-abelian categories~\cite{JMT}, but while doing so, we keep running into groups and Lie algebras
again and again. Essentially, the only further non-abelian
examples we are aware of are categories of groups internal to a
cartesian closed category with pullbacks~\cite{Gray}, and categories of Lie algebras internal to a suitable
symmetric monoidal category~\cite{GG-TAC}.

For Lie algebras, something very interesting happens. Over an infinite field of characteristic different
from~$2$, a variety of non-associative algebras is \LACC\ if and only if it is either abelian or the
variety of all Lie algebras~\cite{GVdL-AIM,GVdL-JPAA}. Thus a purely categorical condition, which
says nothing about anticommutativity or the Jacobi identity, singles out the variety of Lie algebras amongst
all non-abelian varieties of non-associative algebras. In the present article we prove that, for groups,
\LACC\ leaves no room between the abelian varieties and the variety of all groups.
This is further evidence that, in the semi-abelian setting, non-abelian \LACC\ categories are rare,
and that the two main known examples play a very special role amongst them.

\begin{theorem}\label{Theorem Main}
A variety of groups is \LACC\ if and only if it is abelian or it is the variety of all groups.
\end{theorem}

This answers a question raised by Dioguardi Burgio, Mancini and Van der Linden, who proved that the
variety of $2$-nilpotent groups is not \LACC~\cite{DBMVdL}. It is also the counterpart in $\Gp$
of~\cite[Proposition~6.1]{GVdL-AIM}, which says that there is no non-abelian proper \LACC\
subvariety of Lie algebras over an infinite field. For Lie
algebras the proof takes one page, since identities may be assumed to be multilinear. However, in the case of groups, identities can be wild, so the problem becomes much more complex.

In fact, our proof uses no identities at all. Apart from classical group theory, we only use that any variety is closed
under subgroups, quotients and products. The proof is organised around a dichotomy, depending on whether the
variety contains a Heisenberg group. More explicitly, we show that \emph{a \LACC\ variety of groups which
contains a Heisenberg group is the variety of all groups} (Theorem~\ref{Theorem Heisenberg}), and
that \emph{a \LACC\ variety of groups which contains no Heisenberg group is abelian}
(Theorem~\ref{Theorem No Heisenberg}).

Let us give an informal outline of the proof. When a variety $\V$ is \LACC, the functor which sends a
point over a group $B\in\V$ to its kernel has a right adjoint. If~$\V$ is the variety of all groups, this right adjoint applied to a group $G$ is exactly the point induced by the unrestricted wreath product $G \wr B$.
Comparing these two right adjoints, we see that the functions
$f\colon B\to G$ such that $B$ and $f$ generate a subgroup of $G\wr B$ which belongs to~$\V$ are closed under the pointwise
product, so that they form a group $K_B(G)$, and the whole proof consists in computing in this group.

If~$\V$ contains the Heisenberg group over~$\F_p$, in particular it contains~$\F_p$. By taking
pointwise commutators of these functions we eventually see that the wreath
product $\F_p\wr\F_p$ is in~$\V$. From there, we obtain all iterated wreath
products of copies of~$\F_p$, hence all finite $p$-groups, and finally all groups.

If $\V$ contains no Heisenberg group, it is easy to see that all finite groups in~$\V$ are abelian. However, this is not enough since Ol'shanskii constructed
non-abelian varieties in which all finite groups are abelian~\cite{Ol}. Instead, the functions in~$K_B(G)$
become very rigid: we show that a function with finite support which is trivial at one
point is trivial everywhere. Therefore, taking $B$ to be a finite cyclic group eventually settles the case of the varieties
which do not contain $\Z$. For the remaining ones, a reduced power turns
every commutator into a function which is trivial outside a single point, so it must be
trivial.

\section{Preliminaries}\label{Section Preliminaries}
A \defn{variety of groups} is a class $\V$ of groups which is closed under subgroups, quotients and
arbitrary products. By Birkhoff's theorem, this is the same as the class of all groups which satisfy
a given set of identities~\cite{HNeumann}. A variety is called \defn{abelian} if it only contains abelian groups, which is equivalent to saying that it forms an abelian category.

Let $\C$ be a category with finite limits, and let $B$ be an object of $\C$. A \defn{point} over~$B$
is a triple $(E,q,s)$ where $q\colon E\to B$ and $s\colon B\to E$ are morphisms such that $qs=1_B$.
A morphism of points $(E,q,s)\to(E',q',s')$ is a morphism $f\colon E\to E'$ such that $q'f=q$ and
$fs=s'$. We denote the category of points by $\Pt_B(\C)$. Every morphism $g\colon A\to B$ induces, by pulling
back along $g$, the \defn{change-of-base functor} $g^*\colon\Pt_B(\C)\to\Pt_A(\C)$, and $\C$ is said
to be \defn{locally algebraically cartesian closed}, \defn{\LACC} for short, when all these functors have right
adjoints~\cite{BG,Gray}.

Now let $\V$ be a variety of groups and $B\in\V$. Up to isomorphism, the points over $B$ in $\V$ are just
the semidirect products $K\rtimes B$ which belong to $\V$. Given a point $(E,q,s)$, the group $B$ acts
by conjugation through $s$ on the kernel $K$ of $q$, and $E\cong K\rtimes B$. The points over the
trivial group are just the groups of $\V$, and the change of base along the morphism from the trivial
group to $B$ is the \defn{kernel functor} $\Ker_B\colon\Pt_B(\V)\to\V$, which sends a point to the
kernel of its projection, and a morphism of points to its restriction to the kernels. If we see points as actions, this functor just forgets the action.
It has a left adjoint, which sends a group $X\in\V$ to the point $(B + X, (1_B \; 0), \iota_B)$,
where $B+X$ denotes the coproduct in~$\V$.
We write $B\flat X$ for the kernel of this point, which is generated by the elements $bxb^{-1}$ with
$b\in B$ and $x\in X$. If $\V$ is \LACC, then each kernel functor $\Ker_B$ also has a right adjoint
$R_B\colon\V\to\Pt_B(\V)$. Since $\V$ is
semi-abelian, the converse also holds~\cite{Gray}.

Let $B$ and $G$ be groups. We denote by $G^B$ the group of all functions $B\to G$ under
pointwise multiplication, and by $\bar c\in G^B$ the constant function with value $c\in G$. The group $B$
acts on $G^B$ by $(b\cdot f)(b')=f(b'b)$, and the unrestricted
\defn{wreath product} $G\wr B$ is the semidirect product $G^B\rtimes B$. We identify $G^B$ and $B$ with their canonical
subgroups of $G\wr B$, so that $bfb^{-1}=b\cdot f$.
For $f\in G^B$, we denote by $\langle B\cdot f\rangle$ the subgroup of $G^B$ generated by the
functions $b\cdot f$ with $b\in B$, and by $\langle B,f\rangle$ the subgroup of $G\wr B$ generated by
$B$ and $f$, so that $\langle B,f\rangle=\langle B\cdot f\rangle\rtimes B$.

It is known that the right adjoint of the kernel functor $\Ker_B\colon\Pt_B(\Gp)\to\Gp$ sends a group $G$ to the point induced by $G \wr B$.
The counit is the evaluation
at the neutral element $1$ of $B$. If $(E,q,s)$ is a point over $B$ with kernel $K$, then a
homomorphism $\varphi\colon K\to G$ corresponds to the morphism of points $E\to G\wr B$ which sends
$k\in K$ to the function $b\mapsto\varphi(s(b)ks(b)^{-1})$ (see~\cite{DGMVdL} for more details).

For $B$, $G\in\V$ we write
\[
K_B(G)=\{f\in G^B\mid\langle B,f\rangle\in\V\}.
\]

\begin{proposition}\label{Proposition K}
Let $\V$ be a \LACC\ variety of groups, and let $B$, $G\in\V$. Then~$K_B(G)$ is a subgroup of $G^B$
which is stable under the action of $B$. Moreover, the point $R_B(G)$ is isomorphic to $K_B(G)\rtimes B$, which therefore belongs to~$\V$.
\end{proposition}

\begin{proof}
Let $F$ be the free group of $\V$ on one generator~$x$, let $K$ be the kernel of $R_B(G)$, so that
$R_B(G)\cong K\rtimes B$, and let $\varepsilon_G\colon K\to G$ be the counit of the adjunction. The
two adjoints of $\Ker_B$ give bijections
\[
K\cong\Hom_\V(F,K)\cong\Hom_{\Pt_B(\V)}\big(B+F,R_B(G)\big)\cong\Hom_\V(B\flat F,G),
\]
which send an element $k$ of $K$ to the morphism from $B\flat F$ to $G$ that sends $bxb^{-1}$ to $\varepsilon_G(bkb^{-1})$. Since
$B\flat F$ is generated by the elements $bxb^{-1}$, it follows that the map
\[
\kappa\colon K\to G^B,\qquad\kappa(k)(b)=\varepsilon_G(bkb^{-1}),
\]
is an injective homomorphism. It preserves the actions of $B$, since $\kappa(b'kb'^{-1})(b)=\kappa(k)(bb')$ for all $b$, $b'\in B$.

It remains to show that the image of $\kappa$ is $K_B(G)$, that is, that a function $f\in G^B$ is of
the form $b\mapsto\varphi(bxb^{-1})$ for some homomorphism $\varphi\colon B\flat F\to G$ if and only
if $\langle B,f\rangle$ belongs to $\V$. If $\langle B,f\rangle$ is in $\V$, then the canonical homomorphism
$B+F\to\langle B,f\rangle$  restricts to a
homomorphism from $B\flat F$ to $\langle B \cdot f\rangle$, whose composite with the evaluation
at~$1$ sends $bxb^{-1}$ to $(b\cdot f)(1)=f(b)$. Conversely, if $\varphi\colon B\flat F\to G$ is a
homomorphism, then the morphism of points $B+F\to G\wr B$ which corresponds to $\varphi$, as recalled
above, sends $x$ to the function $f\colon b\mapsto\varphi(bxb^{-1})$. Since $B+F$ is generated by $B$
and $x$, its image is $\langle B,f\rangle$, which therefore belongs to $\V$, being a quotient of $B+F$.
Hence $\kappa$ is an isomorphism from $K$ onto $K_B(G)$, which is therefore a subgroup of $G^B$
stable under the action of $B$, and $\kappa$ induces an isomorphism of points from $R_B(G)$ onto
$K_B(G)\rtimes B$.
\end{proof}

This description of the right adjoint is the key use of \LACC\ in the arguments of this paper.
The following proposition gives us some tools to have a better understanding of~$K_B(G)$.

\begin{proposition}\label{Proposition Properties}
Let $\V$ be a \LACC\ variety of groups, and let $B$, $G\in\V$.
\begin{enumerate}
\item For every homomorphism $\varphi \colon B \to G$ and every $c\in G$, the function $f \colon B \to G$ defined by $f(b) = \varphi(b)c\varphi(b)^{-1}$ belongs to $K_B(G)$.
In particular, $K_B(G)$ contains all constant functions.
\item If $f\in K_B(G)$ takes values in a subgroup $G_0$ of $G$, and $\pi\colon G_0\to G_1$ is a
homomorphism with $G_1\in\V$, then $\pi\circ f\in K_B(G_1)$.
\item If $(G_i)_{i\in I}$ is a family of groups in $\V$ and $f_i\in K_B(G_i)$ for all $i\in I$, then
the function $b\mapsto(f_i(b))_{i\in I}$ is in $K_B\big(\prod_{i\in I}G_i\big)$.
\end{enumerate}
\end{proposition}

\begin{proof}
For~(1), consider the projection $G\times B\to B$ with the section
$s(b)=(\varphi(b),b)$. The corresponding morphism of points $G\times B\to G\wr B$,
induced by $1_G$ on the kernel, sends $s(b)$ to~$b$ and $(c,1)$ to~$f$. Hence
$\langle B,f\rangle\in\V$, being a subgroup of its image.
 
To see~(2), observe that the homomorphism $G_0\wr B\to G_1\wr B$ induced by~$\pi$ maps
$\langle B,f\rangle$ onto $\langle B,\pi\circ f\rangle$, so the latter belongs to~$\V$.

Finally, to prove (3), when $I$ is non-empty, the projections induce an embedding
\[
\Big(\prod_{i\in I}G_i\Big)\wr B\longrightarrow\prod_{i\in I}(G_i\wr B)
\]
which maps $\langle B,f\rangle$, where $f(b)=(f_i(b))_{i\in I}$, into
$\prod_{i\in I}\langle B,f_i\rangle\in\V$.
\end{proof}

\begin{corollary}\label{Corollary Commutators}
Let $\V$ be a \LACC\ variety of groups, let $B$, $G\in\V$, and let $\varphi\colon B\to G$ be a
homomorphism. If $B$ is abelian, then the function $b\mapsto[\varphi(b),c]$ belongs to $K_B(G)$ for
every $c\in G$.
\end{corollary}

\begin{proof}
Since $B$ is abelian, the map $b\mapsto\varphi(b)^{-1}$ is a group homomorphism, so the function
$b\mapsto\varphi(b)^{-1}c^{-1}\varphi(b)$ belongs to $K_B(G)$ by Proposition~\ref{Proposition Properties}(1).
Multiplying it by the constant function $\bar c$ gives the
function $b\mapsto[\varphi(b),c]$, so it also belongs to~$K_B(G)$.
\end{proof}

\section{Varieties containing a Heisenberg group}\label{Section Heisenberg}

For a prime~$p$, we write $\Heis(\F_p)$ for the \defn{Heisenberg group} over the field
$\F_p$ with $p$ elements, that is, the group of matrices
\[
\begin{pmatrix}
	1 & x & z\\
	0 & 1 & y\\
	0 & 0 & 1
\end{pmatrix},\qquad x,y,z\in\F_p.
\]
Writing $(x,y,z)$ for this matrix, the multiplication is given by
\[
(x,y,z)(x',y',z')=(x+x',y+y',z+z'+xy').
\]
Let $u=(1,0,0)$, $v=(0,1,0)$ and $w=(0,0,1)$. Then $[u^m,v^n]=w^{mn}$ for all
$m,n\in\Z$.

\begin{lemma}\label{Lemma Heisenberg wreath}
Let $p$ be a prime, let $B$ be a group, and let $\lambda\colon B\to\F_p$ be a surjective
homomorphism. Then there is a surjective homomorphism from the subgroup $\langle B,\lambda\rangle$ of
$\F_p\wr B$ to $\Heis(\F_p)$ whose kernel is the kernel of $\lambda$. In particular, $\langle
B,\lambda\rangle\cong\Heis(\F_p)$ when $\lambda$ is an isomorphism.
\end{lemma}

\begin{proof}
	We write the group $\F_p^B$ additively, so we can see it as a vector space over~$\F_p$. Since $\lambda$ is a homomorphism,
	\[
	b\cdot\lambda=\lambda+\lambda(b)\bar1.
	\]
	By surjectivity of~$\lambda$, these elements generate the two-dimensional subspace
	$A=\langle\lambda,\bar1\rangle$. Therefore, we have $\langle B,\lambda\rangle=A\rtimes B$,
	where $B$ acts on $A$ by
	\[
	b\cdot(y\lambda+z\bar1)=y\lambda+(z+\lambda(b)y)\bar1.
	\]
	Comparing this action with the multiplication formula in~$\Heis(\F_p)$ we obtain a surjective
	homomorphism $(y\lambda+z\bar1,b)\mapsto(\lambda(b),y,z)$ with kernel $\Ker(\lambda)$.
\end{proof}

\begin{theorem}\label{Theorem Heisenberg}
A \LACC\ variety of groups which contains a Heisenberg group is the variety of all groups.
\end{theorem}

\begin{proof}
The idea is to show that a \LACC\ variety $\V$ which contains $\Heis(\F_p)$, for some prime~$p$, is
closed under wreath products with the cyclic group of order~$p$, at least for groups generated by
elements of order~$p$, so that it contains all finite $p$-groups, and hence all groups. So let $\V$
be such a variety, and let $B$ be the additive group of $\F_p$, which lies in $\V$ as a subgroup of
$\Heis(\F_p)$.

We first show that $K_B(\F_p)=\F_p^B$, that is, that $\F_p\wr B$ is in $\V$. Recall that $K_B(\F_p)$
is a subgroup, and hence a subspace, of the $p$-dimensional vector space $\F_p^B$ over $\F_p$. It
contains the constant function $\bar1$ by Proposition~\ref{Proposition Properties}(1), and the identity
function $\iota$ of $\F_p$, because $\langle B,\iota\rangle$ is isomorphic to $\Heis(\F_p)$ by
Lemma~\ref{Lemma Heisenberg wreath}, and therefore belongs to $\V$. Since the pointwise powers
$\bar1,\iota,\dots,\iota^{p-1}$ of $\iota$ in the field $\F_p$ are linearly independent, it is enough
to show that $K_B(\F_p)$ is
closed under pointwise multiplication by $\iota$.

So let $f\in K_B(\F_p)$. Consider the compositions of $f$ and $\iota$ with the inclusions $\F_p \to \Heis(\F_p)$ that send $1$ to $u$ and $v$, respectively.
Then, the functions $b\mapsto u^{f(b)}$ and
$b\mapsto v^b$ belong to $K_B(\Heis(\F_p))$, by Proposition~\ref{Proposition Properties}(2).
Since $K_B(\Heis(\F_p))$ is a group, it also contains their pointwise commutator
\[
b\mapsto[u^{f(b)},v^b]=w^{f(b)b}.
\]
This function takes values in the subgroup $\langle w\rangle$ of $\Heis(\F_p)$, and its composite
with the isomorphism $\langle w\rangle\to\F_p$ which sends $w$ to $1$ is $\iota f$, which is therefore
in $K_B(\F_p)$ by Proposition~\ref{Proposition Properties}(2).

Now let $G\in\V$ be generated by elements of order~$p$. For every $g\in G$ of order~$p$, composition
with the homomorphism $\F_p\to G$ which sends $1$ to $g$ maps $\F_p^B=K_B(\F_p)$ onto
$\langle g\rangle^B$, so that $\langle g\rangle^B\subseteq K_B(G)$ by
Proposition~\ref{Proposition Properties}(2). Since $B$ is finite, these subgroups generate $G^B$, and
therefore $K_B(G)=G^B$, that is, $G\wr B$ belongs to $\V$. Moreover, $G\wr B$ is generated by $B$ and by
the functions which are trivial outside~$0$, and hence again by elements of order~$p$. It follows, by induction on
$n$, that $\V$ contains the iterated wreath products $W_n$ defined by $W_1=B$ and $W_{n+1}=W_n\wr B$.

Since $W_n$ is isomorphic to a Sylow $p$-subgroup of the symmetric group
$S_{p^n}$~\cite{Kaloujnine}, Cayley's theorem and Sylow's theorems imply that every
group of order $p^n$ embeds in $W_n$. Therefore~$\V$ contains all finite $p$-groups.
Finally, free groups are residually finite $p$-groups~\cite{Iwasawa}, so they embed in
products of finite $p$-groups and hence belong to~$\V$. Since every group is a quotient of a free group, $\V=\Gp$.
\end{proof}

\section{Varieties without Heisenberg groups}\label{Section No Heisenberg}

In this section we show that a \LACC\ variety of groups which contains no Heisenberg group is
abelian.

\begin{lemma}\label{Lemma Pairs}
Let $\V$ be a \LACC\ variety of groups which contains no Heisenberg group, and let $a$ and $c$ be
elements of a group $G\in\V$. If $[a,c]$ commutes with $a$, then $[a,c]=1$. Equivalently, if $a$
commutes with $c^{-1}ac$, then $c^{-1}ac=a$.
\end{lemma}

\begin{proof}
Suppose that $[a,c]$ commutes with $a$ but is not trivial, and let $B=\langle a\rangle$, which is
in $\V$. By Corollary~\ref{Corollary Commutators}, the
function
\[
f\colon B\to G,\qquad f(b)=[b,c]
\]
belongs to $K_B(G)$. Since $a$ commutes with $[a,c]=a^{-1}(c^{-1}ac)$, it also commutes with
$c^{-1}ac$, so that $f(a^k)=a^{-k}(c^{-1}ac)^k=[a,c]^k$ for all $k\in\Z$. Thus $f$ is a homomorphism
from $B$ onto the non-trivial cyclic group $\langle[a,c]\rangle$. This group has a surjective homomorphism $\pi$ onto $\F_p$ for some prime $p$, so that $\F_p$ is in $\V$, and
the surjective homomorphism $\pi\circ f\colon B\to\F_p$ belongs to $K_B(\F_p)$ by
Proposition~\ref{Proposition Properties}(2).
Hence $\langle B,\pi\circ f\rangle$ is in $\V$, and so its quotient $\Heis(\F_p)$ also belongs to $\V$ by
Lemma~\ref{Lemma Heisenberg wreath}, which is a contradiction.
\end{proof}

For groups $B$ and $G$, the \defn{support} of a function $f\in G^B$ is the set $\supp f$ of those
$b\in B$ such that $f(b)\neq1$. Since the product of $G^B$ is computed pointwise, and
$(b\cdot f)(b')=f(b'b)$, we have
\[
\supp[f,f']\subseteq\supp f\cap\supp f'\qquad\text{and}\qquad\supp(b\cdot f)=(\supp f)b^{-1}
\]
for all $f$, $f'\in G^B$ and $b\in B$.

\begin{lemma}\label{Lemma Rigidity}
Let $\V$ be a \LACC\ variety of groups which contains no Heisenberg group, and let $B$, $G\in\V$.
If the support of a function $f\in K_B(G)$ is finite and different from~$B$, then $f$ is
trivial.
\end{lemma}

\begin{proof}
Suppose the contrary, and choose a non-trivial $f\in K_B(G)$ whose support $S$ is finite, different
from~$B$, and as small as possible. Let $s\in S$ and $t\in B\setminus S$, and let $b=t^{-1}s$, so
that $t=sb^{-1}$ lies in $\supp(b\cdot f)=Sb^{-1}$. The commutator $[f,b\cdot f]$ is in $K_B(G)$,
and its support is contained in $S\cap Sb^{-1}$, which is smaller than $S$, because
$Sb^{-1}$ has as many elements as $S$ and contains $t\notin S$. Hence $[f,b\cdot f]=1$ by the
minimality of $S$. Thus $f$ commutes with its conjugate $b\cdot f=bfb^{-1}$ in the group
$\langle B,f\rangle$, which is in $\V$, and Lemma~\ref{Lemma Pairs} gives $b\cdot f=f$. This is
impossible, since $t\in\supp(b\cdot f)$ but $t\notin\supp f$.
\end{proof}

\begin{corollary}\label{Corollary Pairs}
Let $\V$ be a \LACC\ variety of groups which contains no Heisenberg group, and let $G\in\V$.
\begin{enumerate}
\item $G'=G''$.
\item If $a\in G$ is such that $a^k$ is central for some $k\neq0$, then $a$ is central.
\item If $\Z\notin\V$, then $G$ is abelian.
\end{enumerate}
\end{corollary}

\begin{proof}
For~(1), observe that by Lemma~\ref{Lemma Pairs}, every abelian normal subgroup of a group in~$\V$ is central,
and every group in~$\V$ of nilpotency class at most two is abelian.
Then, we just apply these two observations to $G/G''$: its abelian derived subgroup $G'/G''$
is central, so $G/G''$ is abelian and $G'=G''$.	

To see~(2), let us assume first that $a$ has finite order. Then $B=\langle a\rangle$ is a finite cyclic
group in~$\V$, and for every $c\in G$ the function $b\mapsto[b,c]$ belongs to $K_B(G)$ by
Corollary~\ref{Corollary Commutators}. Its support is finite and does not contain~$1$, so it is
trivial by Lemma~\ref{Lemma Rigidity}. In particular, $[a,c]=1$. Therefore, torsion elements are
central in every group in~$\V$. Assume now that $a^k\in Z(G)$ for some $k\neq0$. Then the image of
$a$ in $G/Z(G)$ is a torsion element, so it is central. Hence $[a,c]$ belongs to $Z(G)$ for all
$c\in G$, and $a\in Z(G)$ by Lemma~\ref{Lemma Pairs}.
Finally, if $\Z\notin\V$, then every element of $G$ has finite order, so~(3) follows from~(2).
\end{proof}

Let us focus now on the case of \LACC\ varieties that do not contain any Heisenberg group but do contain $\Z$.

\begin{lemma}\label{Lemma Intervals}
Let $\V$ be a \LACC\ variety of groups which contains no Heisenberg group and such that $\Z\in\V$,
and let $G\in\V$. For every $r\geq1$ and every $g\in G'$, there is a map $f\in K_\Z(G)$ such that
$f(0)=g$ and $f(k)=1$ whenever $0<|k|\leq r$.
\end{lemma}

\begin{proof}
For every subset $I$ of $\Z$, let us define
\[
A_I=\{f(0)\mid f\in K_\Z(G)\text{ and }f(k)=1\text{ for all }k\in I\}.
\]
It is easy to see that $A_I$ forms a normal subgroup of $G$. We have to show that
$G'\subseteq A_I$ for $I=\{k\in\Z\mid0<|k|\leq r\}$.

We first show that $G'\subseteq A_{\{n\}}$ for every $n\neq0$. Let $a$, $c\in G$.
By Corollary~\ref{Corollary Commutators}, the function $m\mapsto[a^{-m},c]$ belongs to $K_\Z(G)$.
Since $K_\Z(G)$ is stable under the action of $\Z$ by Proposition~\ref{Proposition K}, the map
\[
\Z\to G,\qquad m\mapsto[a^{n-m},c],
\]
also belongs to $K_\Z(G)$, so $[a^n,c]\in A_{\{n\}}$.
Hence the $n$-th power of every element of
$G/A_{\{n\}}$ is central. Since $G/A_{\{n\}}$ is in $\V$, Corollary~\ref{Corollary Pairs}(2) implies
that it is abelian, that is, $G'\subseteq A_{\{n\}}$.

Now, if $f\in K_\Z(G)$ is trivial on a subset $J$ of $\Z$ and $f'\in K_\Z(G)$ is trivial on a
subset $J'$, then $[f,f']$ is trivial on $J\cup J'$ and takes the value $[f(0),f'(0)]$ at $0$, so that
$[A_J,A_{J'}]\subseteq A_{J\cup J'}$.
In particular, if $A_J$ and $A_{J'}$ both contain $G'$, then $A_{J\cup J'}$ contains
$[G',G']=G''=G'$ by Corollary~\ref{Corollary Pairs}(1). Since $I$ is a finite union of sets $\{n\}$
with $n\neq0$, we conclude that $G'\subseteq A_I$.
\end{proof}

\begin{theorem}\label{Theorem No Heisenberg}
A \LACC\ variety of groups which contains no Heisenberg group is abelian.
\end{theorem}

\begin{proof}
Let $\V$ be such a variety. If $\Z\notin\V$, then
$\V$ is abelian by Corollary~\ref{Corollary Pairs}(3). Otherwise, let $G\in\V$ and $g\in G'$. By Lemma~\ref{Lemma Intervals}, for every $r\geq1$ there is a map $f_r\in K_\Z(G)$ such
that $f_r(0)=g$ and $f_r(k)=1$ whenever $0<|k|\leq r$.

Let $\pi\colon G^\N\to\widehat G$ be the quotient of the group
$G^\N$ of all sequences $(g_r)_{r\geq1}$ of elements of $G$ by its normal subgroup of sequences which
are eventually equal to $1$, so that two sequences have the same image in $\widehat G$ exactly when
they agree from some index on. This reduced power $\widehat G$ of $G$ lies in $\V$, and by
Proposition~\ref{Proposition Properties} the function
\[
\widehat f\colon\Z\to\widehat G,\qquad \widehat f(k)=\pi\big((f_r(k))_{r\geq1}\big)
\]
is in $K_\Z(\widehat G)$. If $k\neq0$, then $f_r(k)=1$ for all $r\geq|k|$, so that
$\widehat f(k)=1$. Hence $\supp\widehat f\subseteq\{0\}$, and $\widehat f$ is trivial by Lemma~\ref{Lemma Rigidity}. In particular,
$\widehat f(0)=\pi\big((g)_{r\geq1}\big)$ is trivial, that is, the constant sequence with value $g$ is
eventually equal to $1$, so that $g=1$. Thus $G'=1$ for every $G\in\V$, that is, $\V$ is abelian.
\end{proof}

\section*{Acknowledgements}
We would like to thank James Gray and Tim Van der Linden for many fruitful discussions over the years about this particular problem.

\section*{AI disclosure statement}
We used Claude Fable~5.2, Claude Opus~5.5 and Claude Opus~5.6 (Anthropic), and ChatGPT Astra~6.3 (OpenAI),
to help find and simplify the proofs, to search the literature, and to draft and revise parts of the text.
We have verified all the mathematical content and take full responsibility for the article.


\begin{thebibliography}{10}

\bibitem{BG} D.~Bourn and J.~R.~A. Gray, \emph{Aspects of algebraic exponentiation}, Bull. Belg.
Math. Soc. Simon Stevin \textbf{19} (2012), no.~5, 821--844.

\bibitem{DGMVdL} B.~S. Deval, X.~Garc\'ia-Mart\'inez, and T.~Van~der Linden, \emph{A universal
{K}aluzhnin--{K}rasner embedding theorem}, Proc. Amer. Math. Soc. \textbf{152} (2024), no.~12, 5039--5053.

\bibitem{DBMVdL} A.~Dioguardi~Burgio, M.~Mancini, and T.~Van~der Linden, \emph{Weak action
representability of $2$-nilpotent groups}, preprint
\href{https://arxiv.org/abs/2604.22578}{arXiv:2604.22578}, 2026.

\bibitem{GG-TAC} X.~Garc\'ia-Mart\'inez and J.~R.~A. Gray, \emph{Algebraic exponentiation for Lie
algebras}, Theory Appl. Categ. \textbf{36} (2021), no.~11, 288--305.

\bibitem{GVdL-AIM} X.~Garc\'ia-Mart\'inez and T.~Van~der Linden, \emph{A characterisation of Lie
algebras via algebraic exponentiation}, Adv. Math. \textbf{341} (2019), 92--117.

\bibitem{GVdL-JPAA} X.~Garc\'ia-Mart\'inez and T.~Van~der Linden, \emph{A characterisation of Lie
algebras amongst anti-commutative algebras}, J. Pure Appl. Algebra \textbf{223} (2019), 4857--4870.

\bibitem{Gray-thesis} J.~R.~A. Gray, \emph{Algebraic exponentiation and internal homology in general
categories}, Ph.D. thesis, University of Cape Town, 2010.

\bibitem{Gray-Lie} J.~R.~A. Gray, \emph{Algebraic exponentiation for categories of Lie algebras}, J.
Pure Appl. Algebra \textbf{216} (2012), 1964--1967.

\bibitem{Gray} J.~R.~A. Gray, \emph{Algebraic exponentiation in general categories}, Appl. Categ.
Structures \textbf{20} (2012), 543--567.

\bibitem{Iwasawa} K.~Iwasawa, \emph{Einige S\"atze \"uber freie {G}ruppen}, Proc. Imp. Acad. Tokyo
\textbf{19} (1943), 272--274.

\bibitem{JMT} G.~Janelidze, L.~M\'arki, and W.~Tholen, \emph{Semi-abelian categories}, J. Pure Appl.
Algebra \textbf{168} (2002), no.~2--3, 367--386.

\bibitem{Kaloujnine} L.~Kaloujnine, \emph{La structure des $p$-groupes de {S}ylow des groupes
sym\'etriques finis}, Ann. Sci. \'Ecole Norm. Sup. (3) \textbf{65} (1948), 239--276.

\bibitem{HNeumann} H.~Neumann, \emph{Varieties of groups}, Ergebnisse der Mathematik und ihrer
Grenzgebiete, vol.~37, Springer-Verlag, 1967.

\bibitem{Ol} A.~Yu. Ol'shanskii, \emph{Varieties in which all finite groups are abelian}, Mat. Sb.
(N.S.) \textbf{126(168)} (1985), 59--82, English translation in Math. USSR-Sb. \textbf{54} (1986),
57--80.

\end{thebibliography}
\end{document}